\documentclass[12pt,reqno]{amsart}
\usepackage{amssymb}
\usepackage{graphicx}
\usepackage{xcolor}
\usepackage{longtable}
\usepackage{float}

\usepackage[all]{xy}

\theoremstyle{plain}
\newtheorem{prop}{Proposition}[section]
\newtheorem{theo}[prop]{Theorem}
\newtheorem{coro}[prop]{Corollary}
\newtheorem{lemm}[prop]{Lemma}
\theoremstyle{remark}

\theoremstyle{definition}

\newtheorem{rema}[prop]{Remark}

\newtheorem{exam}[prop]{Example}
\numberwithin{equation}{section}

\newcommand\bQ{{\mathbb Q}}

\newcommand\bZ{{\mathbb Z}}

\newcommand\bN{{\mathbb N}}

\newcommand\bF{{\mathbb F}}

\newcommand\rH{{\mathrm H}}

\DeclareMathOperator{\rk}{rk}

\DeclareMathOperator{\Cl}{Cl}

\DeclareMathOperator{\Hom}{Hom}
\DeclareMathOperator{\End}{End}
\DeclareMathOperator{\Aut}{Aut}

\DeclareMathOperator{\Gal}{Gal}

\newcommand{\eqto}{\stackrel{\lower1.5pt\hbox{$\scriptstyle\sim\,$}}\to}

\begin{document}
\title[Stably permutation modules]{Effective detection of stably permutation modules over finite groups}

\author{Andrew Kresch}
\address{
  Institut f\"ur Mathematik,
  Universit\"at Z\"urich,
  Winterthurerstrasse 190,
  CH-8057 Z\"urich, Switzerland
}
\email{andrew.kresch@math.uzh.ch}

\author{Yuri Tschinkel}
\address{
  Courant Institute,
  251 Mercer Street,
  New York, NY 10012, USA
}
\email{tschinkel@cims.nyu.edu}

\address{Simons Foundation\\
160 Fifth Avenue\\
New York, NY 10010\\
USA}

\date{December 30, 2026}

\begin{abstract}
We give an effective procedure to decide whether a given module over a finite group, finitely generated and free as an abelian group, is stably permutation.
\end{abstract}

\maketitle

\section{Introduction}
\label{sec.intro}
Let $G$ be a finite group.
We are interested in $G$-modules, i.e., left $\bZ[G]$-modules, which as
$\bZ$-modules are finitely generated and free.
Among these, some interesting classes are:
\begin{itemize}
\item \emph{permutation modules}, direct sums of modules of the form $\bZ[G/H]$,
\item \emph{stably permutation modules}, those which upon passage to
direct sums with suitable permutation modules becomes permutation,
\item \emph{invertible modules}, direct summands of permutation modules.
\end{itemize}

An effective procedure is available to decide whether
two explicitly given $G$-modules (finitely generated and free as $\bZ$-modules)
are isomorphic \cite[Cor.\ 4]{grunewaldsegal}.
Taking $H_1$, $\dots$, $H_r$ to be conjugacy classes representatives of
the subgroups of $G$,
it is possible to decide whether an explicitly given
$G$-module $M$ is permutation by listing all direct sums of
modules of the form $\bZ[G/H_i]$ of the given rank and testing each for
isomorphism with $M$.
Testing whether $M$ is invertible is straightforward.
With
\begin{equation}
\label{eqn.P}
P:=\bZ[G/H_1]\oplus\dots\oplus \bZ[G/H_r],
\end{equation}
$M$ is a direct summand of $P^s$ if and only if there exist
$$
\varphi_1, \dots, \varphi_s\in \Hom_G(P,M) \quad \text{
and } \quad  \psi_1, \dots, \psi_s\in \Hom_G(M,P)
$$ 
with
$$
\varphi_1\circ\psi_1+\dots+\varphi_s\circ\psi_s=1_M.
$$
So $M$ is invertible if and only if
\begin{equation}
\label{eqn.invertibletest}
1_M\in \bZ\langle \varphi\circ\psi\rangle_{\varphi\in \Hom_G(P,M), \psi\in \Hom_G(M,P)}.
\end{equation}
However, an effective procedure to test whether $M$ is stably permutation
appears not to be available in the literature.

The purpose of this note is to supply such a procedure (Corollary \ref{cor.main}).
This is based on the ability to compute in the
Grothendieck group of finitely generated projective modules
over an order in a semi-simple $\bQ$-algebra (Theorem \ref{thm.main}), which reduces to the determination of the locally free class group.
A general procedure to determine the locally free class group is available, due to Bley and Boltje \cite{bleyboltje}.
When $M$ is stably permutation, we obtain (Remark \ref{rem.UV}) explicit
permutation modules $U$ and $V$, such that
\[
M\oplus U \cong V.
\]
Section \ref{sec.exa} is concerned with
the locally free class group, used in this procedure;
specific examples and a general description are presented.
Section \ref{sec.stableclasses} establishes the boundedness of stable permutation classes of modules with bounded group cohomology (Theorem \ref{thm.modulebound}).

Interest in these conditions on $G$-modules $M$ is fueled, for instance,
by connections with arithmetic geometry.
To an algebraic torus $T$ over a field $k$
with $G=\Gal(K/k)$ for a Galois splitting field $K/k$, we denote by $M$ the
character module of $T$.
Then $M$ has a flasque resolution $$
0\to M\to Q\to F\to 0,
$$
$Q$ a permutation module, $F$ flasque and unique up to
similarity $E\sim F$ if and only if there exist
permutation modules $R$ and $S$ with 
$$
E\oplus R\cong F\oplus S;
$$
cf.\ \cite[\S 1]{CTStores}.
As a $k$-variety, $T$ is stably rational if and only if $F$ is stably permutation
\cite[Thm.\ 1.2]{EMquasi} and is retract rational ($k$ assumed infinite) if and only if
$F$ is invertible \cite[Thm.\ 3.14]{saltmanretract}.
These connections have inspired further research efforts, including
stably rational classification in dimensions $\le 5$ \cite{voskresenskiitwo} \cite{kunyavskiithree} \cite{hoshiyamasaki}.

\section{Preliminaries}
\label{sec.prelim}
We continue with the notation of the Introduction: a finite group $G$,
conjugacy class representatives $H_1$, $\dots$, $H_r$ of the subgroups of $G$,
and $P$ from \eqref{eqn.P}.
We let
\begin{equation}
\label{eqn.Lambda}
\Lambda:=\End_G(P)^{\mathrm{op}},
\end{equation}
where the passage to the opposite algebra is made so that
we may continue to work with left modules.
The fully faithful functor
\begin{equation}
\label{eqn.HomGP}
\Hom_G(P,{-}),
\end{equation}
from $G$-modules to $\Lambda$-modules,
restricts to an equivalence of categories of
invertible $G$-modules with
finitely generated projective $\Lambda$-modules.

Since 
$$
\Hom_G(\bZ[G/H],{-})\cong ({-})^H
$$ 
and permutation modules have trivial
$\mathrm{H}^1$, every extension of one invertible $G$-module by another
is split.
So an invertible $G$-module is stably permutation
if and only if its class in the Grothendieck group of invertible $G$-modules
lies in $\bZ$-span of the classes of $\bZ[G/H_i]$, $i=1$, $\dots$, $r$, and
the functor \eqref{eqn.HomGP} induces an isomorphism from the Grothendieck group of invertible $G$-modules to
\[ K_0(\Lambda), \]
the Grothendieck group
of finitely generated projective $\Lambda$-modules; cf.\ \cite[Rmk.\ 1]{FGCG}

There is also the locally free class group
\[ \Cl(\Lambda); \]
cf.\ \cite{yulocallyfree}.
This is the rank zero subgroup of the
Grothendieck group of finitely generated locally free $\Lambda$-modules (i.e., in the genus of $\Lambda^d$ for some $d$).
By abuse of notation, when $M$ is a finitely generated locally free $\Lambda$-module we write $[M]\in \Cl(\Lambda)$, for $[M]-[\Lambda^d]$, where $d$ is the rank of $M$.

\section{Main result}
\label{sec.main}
We state our main result after a straightforward structural fact.

\begin{prop}
\label{prop.structure}
Let $\Lambda$ be an order in a semi-simple $\bQ$-algebra $A$.
We denote by $\Gamma$ a maximal order in $A$ containing $\Lambda$,
by $S$ the set of prime divisors of $[\Gamma:\Lambda]$,
by $t$ the number of isomorphism classes of simple $A$-modules, and by $t_p$
for $p\in S$ the number of isomorphism classes
of simple $\Lambda/p\Lambda$-modules.
Then the simple module multiplicities,
after tensoring with $\bQ$, respectively passing to the quotient by $p$ and
further quotient by the Jacobson radical of $\Lambda/p\Lambda$, define a group homomorphism
\[ \rho\colon K_0(\Lambda)\to \bZ^t\times\prod_{p\in S}\bZ^{t_p} \]
with kernel $\Cl(\Lambda)$.
\end{prop}

\begin{proof}
This is a well-defined group homomorphism, with
$\Cl(\Lambda)\subset \ker(\rho)$.
For the reverse containment, let
$M$ be a finitely generated projective $\Lambda$-module and $d\in \bN$ with
$[M]-d[\Lambda]\in \ker(\rho)$, and let $p$ be a prime number.
If $p\notin S$, then $\Lambda\otimes \bZ_{(p)}$
is a maximal order over $\bZ_{(p)}$,
and from $M\otimes \bQ\cong A^d$
we obtain 
$$
M\otimes \bZ_{(p)}\cong (\Lambda\otimes \bZ_{(p)})^d
$$
by the structure of modules over a maximal order, specifically,
\cite[Thm.\ 18.10]{reinermaximalorders}.
We suppose $p\in S$, let
\[ \overline{\Lambda}_p:=\Lambda/p\Lambda\qquad\text{and}\qquad \overline{M}_p:=M/pM, \]
and let $J_p$ denote the Jacobson radical of $\overline{\Lambda}_p$.
To show that
$M\otimes \bZ_{(p)}$ is a free $(\Lambda\otimes \bZ_{(p)})$-module 
of rank $d$, it suffices to verify that
$\overline{M}_p$ is a free $\overline{\Lambda}_p$-module of rank $d$.
For this, it suffices to show that
$\overline{M}_p/J_p\overline{M}_p$ is a free $\overline{\Lambda}_p/J_p$-module
of rank $d$, which we get from the equality in the $\bZ^{t_p}$-component of $\rho([M])$ and $\rho([\Lambda^d])$.
Indeed, generally for
a unital ring $R$ with Jacobson radical $J$ and a
finitely generated projective $R$-module $P$,
if $P/JP$ is a free $(R/J)$-module of rank $d$, then $P$ is a free $R$-module of rank $d$.
(Lifts to $P$ of basis elements of $P/JP$ supply $R^d\to P$, and this is surjective by Nakayama's lemma,
split surjective since $P$ is projective, and an isomorphism by another application of Nakayama's lemma).
\end{proof}

\begin{theo}
\label{thm.main}
Let $\Lambda$ be an order in a semi-simple $\bQ$-algebra $A$, given explicitly by
a $\bZ$-basis and multiplication table, $r\in \bN$, and
$P_1$, $\dots$, $P_r$, finitely generated
projective $\Lambda$-modules, each given explicitly by a $\bZ$-basis and matrices representing
scalar multiplication.
Then there is an effective procedure to determine a
finitely generated abelian group $B$ and elements $b_1$, $\dots$, $b_r\in B$,
which under an isomorphism
\[ B\cong \langle [P_1],\dots,[P_r]\rangle \subset K_0(\Lambda) \]
correspond respectively to $[P_1]$, $\dots$, $[P_r]\in K_0(\Lambda)$.
\end{theo}

\begin{proof}
With $\rho$ from Proposition \ref{prop.structure}
we determine
\[ \Xi:=\langle \rho([P_1]),\dots,\rho([P_r])\rangle\subset \bZ^t\times\prod_{p\in S}\bZ^{t_p} \]
and explicit $\bZ$-linear combinations
of $[P_1]$, $\dots$, $[P_r]$, mapping to a $\bZ$-basis of $\Xi$.
Then we have an exact sequence
\[ 0\to \Cl(\Lambda)\to \rho^{-1}(\Xi)\to \Xi\to 0 \]
with explicit splitting.
With the effective procedure of Bley and Boltje \cite{bleyboltje} we determine
the finite abelian group $\Cl(\Lambda)$, meaning that its
isomorphism type may be found and, with respect to a chosen presentation,
we may effectively determine $[M]\in \Cl(\Lambda)$
for any finitely generated locally free $\Lambda$-module $M$.
Working in 
$$
\rho^{-1}(\Xi)\cong \Cl(\Lambda)\oplus \Xi,
$$
it is now
straightforward to determine $B$ and $b_1$, $\dots$, $b_r\in B$, as claimed.
\end{proof}

\begin{coro}
\label{cor.main}
Let $G$ be a finite group and $M$ a $G$-module,
finitely generated and free as a $\bZ$-module, given explicitly
by a $\bZ$-basis and matrices representing the $G$-action.
There is an effective procedure to test whether $M$ is stably permutation.
\end{coro}

\begin{proof}
We have seen (Section \ref{sec.prelim}) that
$M$ is stably permutation
if and only if $M$ is invertible and determines,
by the functor \eqref{eqn.HomGP}, a class in $K_0(\Lambda)$
in the $\bZ$-span of the classes determined by $\bZ[G/H_i]$, $i=1$, $\dots$, $r$.
The test \eqref{eqn.invertibletest} detects invertibility.
We conclude by Theorem \ref{thm.main}.
\end{proof}

\begin{rema}
\label{rem.various}
Although the determination of $\Cl(\Lambda)$ in \cite{bleyboltje} is presented in algorithmic form only in the case that $\Lambda$ is a group ring, the ingredients there that are specific to that case are available for general $\Lambda$:
\begin{itemize}
\item finding the primitive central idempotents of $A$ \cite[Sect.\ 1.8]{bremner},
\item determining the local Schur indices (including real ones) of the simple factors of $A$ and a maximal order containing $\Lambda$ \cite[Sect.\ 3]{nebesteel}.
\end{itemize}
For $\Lambda$ in \eqref{eqn.Lambda} a description of $\Cl(\Lambda)$, in more classical terms as a ray class group, is given in Proposition \ref{prop.ClLambda}, below.
\end{rema}

\begin{rema}
\label{rem.UV}
A positive outcome to the test in Corollary \ref{cor.main} yields
the equality in $K_0(\Lambda)$, with $\Lambda$ as in \eqref{eqn.Lambda}, of the classes determined by the functor \eqref{eqn.HomGP} from $M$ and an explicitly determined formal $\bZ$-linear combination of
the $\bZ[G/H_i]$.
This translates into an explicit permutation module $U$ such that $M\oplus U$ is a stably free $\bZ[G]$-module.
Adding a free factor if necessary, we may suppose that $M\oplus U$ locally free of rank $s\ge 2$.
Then stable freeness implies freeness \cite[Thm.\ 1]{FLF}, so
$M\oplus U\cong P^s$.
\end{rema}

\section{The class group $\Cl(\Lambda)$}
\label{sec.exa}
This section explores the class group $\Cl(\Lambda)$, with
the notation of Section \ref{sec.prelim}.
We continue to work with $G$-modules that are finitely generatd and free as $\bZ$-modules.

We start with examples of non-permutation stably permutation modules, that
illustrate Corollary \ref{cor.main} and phenomena around $\Cl(\Lambda)$.
More such examples may be found, e.g., in \cite[Chap.\ 1]{hoshiyamasaki}.
Determination of the map $\rho$ of Proposition \ref{prop.structure} is straightforward.
The description of $\Cl(\Lambda)$, in
\cite{bleyboltje}, is as an explicit quotient of a ray class group in the center of $\Lambda$.

\begin{exam}
\label{exa.S3}
For $G=\mathfrak{S}_3$, the ray class group may be taken as a sum of copies of $\Cl_{6\bZ}(\bQ)$, which is already trivial.
So $\Cl(\Lambda)=0$.
The stably permutation property for the non-permutation $\mathfrak{S}_3$-module of \cite[R1]{CTStores} is thus obtainable just from the map $\rho$ of Proposition \ref{prop.structure}.
\end{exam}

The homomorphism
\begin{equation}
\label{eqn.toClLambda}
\Cl(\bZ[G])\to \Cl(\Lambda),
\end{equation}
determined by the functor \eqref{eqn.HomGP}, is surjective, by the equivalence of categories mentioned at the beginning of Section \ref{sec.prelim}.

\begin{exam}
\label{exa.Q8}
For the quaternion group $G=\mathfrak{Q}_8$, an example is given in \cite{swaninduced} of the non-free projective $\bZ[G]$-module 
$$
I=3\bZ[G]+\bZ\cdot\sum_{g\in G}g\subset \bZ[G], \quad \text{with} \quad I\oplus \bZ\cong \bZ[G]\oplus \bZ.
$$
By \cite{martinet},
$0\ne [I]\in \Cl(\bZ[G])\cong \bZ/2\bZ$.
Thus
$\Cl(\Lambda)=0$.
\end{exam}

As the next example illustrates, is also possible for a projective $\bZ[G]$-module to map to a nonzero class in $\Cl(\Lambda)$, yet be stably permutation.

\begin{exam}
\label{exa.60}
Let $G=C_{15}\rtimes C_4$,
semidirect product for a homomorphism $C_4\to \Aut(C_{15})\cong \Aut(C_5)\times \Aut(C_3)$ that is injective and nontrivial on both factors.
One of the simple factors of $\bQ[G]$ is a $4\times 4$-matrix algebra over the quadratic number field $\bQ(\sqrt{-15})$, which has class number $2$.
Let $I$ be a full ideal in $\bZ[G]$,
such that
\[ \mathrm{M}_4\Bigl(\bZ\Bigl[\frac{1+\sqrt{-15}}{2}\Bigr]\Bigr)\otimes_{\bZ[G]}I \]
represents (by Morita equivalence) the
non-trivial ideal class in the class group of $\bQ(\sqrt{-15})$.
Then \cite[Exa.\ 4.3]{EMquasiII} reveals that
\[
I\oplus \bZ[G/C_4]^2\oplus \bZ[G/C_3\times C_2]\oplus \bZ[G/C_5\rtimes C_2]\oplus \bZ^2
\]
is isomorphic to
\[
\bZ[G]\oplus \bZ[G/C_2]\oplus \bZ[G/C_3\rtimes C_4]^2\oplus \bZ[G/C_5\rtimes C_4]^2\oplus \bZ[G/C_{15}\rtimes C_2].
\]
\end{exam}

The kernel of the homomorphism \eqref{eqn.toClLambda} admits several descriptions; here, $M$ denotes a projective $\bZ[G]$-module and $d$, the rank of $M$:
\begin{itemize}
\item directly, as the classes $[M]$ of projective $\bZ[G]$-modules $M$ with
$M\oplus P^s\cong \bZ[G]^d\oplus P^s$ for some $s\in \bN$;
\item as the classes $[M]$, for $M$ with $M\oplus Q\cong \bZ[G]^d\oplus Q$ for some permutation module $Q$;
\item as the classes $[M]$, for $M$
with $M\oplus X\cong \bZ[G]^d\oplus X$ for some $G$-module $X$;
\item as the kernel of the surjective homomorphism
\begin{equation}
\label{eqn.toClMaximalOrder}
\Cl(\bZ[G])\to \Cl(\Omega),
\end{equation}
where $\Omega$ denotes a maximal order in $\bQ[G]$ containing $\bZ[G]$.
\end{itemize}
The first two descriptions are clearly equivalent.
The remaining identifications are due to Oliver \cite[Lemma 1 and Thm.\ 5]{oliver}.
Standard notation for the kernel of \eqref{eqn.toClMaximalOrder}, equal to the kernel of \eqref{eqn.toClLambda}, is
\[ D(\bZ[G]). \]

\begin{prop}
\label{prop.ClLambda}
Let $G$ be a finite group, $\Lambda$ as in \eqref{eqn.Lambda}, and $\Omega$ a maximal order in $\bQ[G]$ containing $\bZ[G]$.
By means of the surjective homomorphisms \eqref{eqn.toClLambda}--\eqref{eqn.toClMaximalOrder} we have
\[ \Cl(\Lambda)\cong \Cl(\Omega)\cong \Cl_{+}(C), \]
where $C$ denotes the center of $\bQ[G]$ and, writing $C\cong K_1\times\dots\times K_t$, we let $\Cl_{+}(C)$ denote the product of the ray class groups $\Cl_{\mathfrak{m}_{\infty,i}}(K_i)$, where the modulus $\mathfrak{m}_{\infty,i}$ is the set of real embeddings of $K_i$ for which the corresponding factor of $\bQ[G]$ is a matrix algebra over the quaternions.
\end{prop}

\begin{proof}
The first isomorphism holds by the equality of the kernels of \eqref{eqn.toClLambda} and \eqref{eqn.toClMaximalOrder}.
The second isomorphism is due to Swan \cite[Thm.\ 1]{swanmaximal}.
\end{proof}

\begin{rema}
\label{rem.Cq}
The phenomenon revealed in Example \ref{exa.60} is captured by the distinction between $D(\bZ[G])$ and the subgroup
\[
C^q(\bZ[G])=\{[M]\in \Cl(\bZ[G])\,|\,\text{$M$ is stably permutation}\}
\]
of $\Cl(\bZ[G])$,
introduced in \cite{EMquasi}.
Generally,
\[
D(\bZ[G])\subseteq C^q(\bZ[G]).
\]
The containment is shown to be equality
for several classes of groups $G$ in
\cite{EMquasi}, \cite{EMquasiII},
and examples are given of groups $G$ for which
the containment is strict, including the one in Example \ref{exa.60}.
\end{rema}

\section{Stable permutation classes of modules}
\label{sec.stableclasses}
We continue to work with a finite group $G$ and $G$-modules that are finitely generated and free as $\bZ$-modules, henceforth, \emph{$G$-lattices}.
We are interested in the possibility of
bounding the stable permutation classes of $G$-lattices.
From the Introduction we recall stable permutation equivalence of $G$-lattices
\[ L\sim M\quad \Leftrightarrow\quad
\exists\,\text{permutation modules }R,S:\,L\oplus R\cong M\oplus S, \]
Since group cohomology $\rH^1(G,{-})$ is invariant under stable permutation equivalence, any bound on stable permutation classes (for nontrivial $G$) requires a bound on $\rH^1(G,{-})$.

We also introduce analogous equivalence relations with free, respectively projective factors
\begin{align*}
L\sim_f M\quad &\Leftrightarrow\quad
\exists\,q,r\in \bN:\,L\oplus \bZ[G]^q\cong M\oplus \bZ[G]^r, \\
L\sim_s M\quad &\Leftrightarrow\quad
\exists\,\text{projective modules }P,Q:\,L\oplus P\cong M\oplus Q.
\end{align*}
These relations admit another invariant, the zeroth \emph{Tate cohomology} group, which we recall is the quotient
$$
\widehat{\rH}^0(G,M)=M^G/N_GM, \qquad N_G=\sum_{g\in G}g\in \bZ[G],
$$
of $G$-invariants by norms.
The relation $\sim_f$ is stronger than $\sim$.

The relation $\sim_s$ is the same as isomorphism in the \emph{stable $G$-module category} $\mathrm{stmod}(\bZ[G])$ of finitely generated $G$-modules, with
morphisms
\[ \Hom_G(M,N)/\{b\circ a\,|\,\text{projective }P,\, M\stackrel{a}\to P,\, P\stackrel{b}\to N\} \]
from $M$ to $N$; we use the
standard notation $\underline{\Hom}_G(M,N)$.

The next result achieves the stated goal of bounding the stable permutation classes of $G$-lattices with bounded $\widehat{\rH}^0$ and $\rH^1$.

\begin{theo}
\label{thm.modulebound}
Let $G$ be a finite group, and
for each prime divisor $p$ of $|G|$, let $P_p$ be a $p$-Sylow subgroup
of $G$.
Fix $c\in\bN$. The $G$-lattices $M$ satisfying
\[
 |\widehat{\rH}^{0}(P_p,M)|\cdot|\rH^1(P_p,M)|\leq p^c
 \qquad\text{for all }p\mid |G|
\]
represent finitely many equivalence classes for the relation $\sim_f$ of isomorphism after adding free factors.
\end{theo}

The proof uses some facts about modules over $p$-groups.

\begin{lemm}
\label{lem.pgroup}
Suppose that $G$ is a $p$-group.
Let $k=\bF_p$ and $N_G=\sum_{g\in G}g\in k[G]$.
Let $V$ be a finitely generated $k[G]$-module.
\begin{itemize}
\item[(i)] We have $\dim_k V\le |G|\dim_kV^G$.
\item[(ii)] For $V$ to admit a decomposition $V\cong k[G]\oplus W$ for some $k[G]$-module $W$, it is necessary and sufficient to have $N_GV\ne 0$.
\end{itemize}
\end{lemm}

\begin{proof}
The proofs of both statements use standard facts,
injectivity of $k[G]$ as $k[G]$-module and
nontriviality of the invariants of a nonzero $k[G]$-module.
For (i), we let $d=\dim_kV^G$ and use a $k$-basis to
identify $V^G$ with the invariant submodule of $k[G]^d$.
By injectivity, $V^G\to k[G]^d$ extends to $V\to k[G]^d$, say with kernel $K$.
We have $K^G=0$ by left exactness of $G$-invariants, thus $K=0$.
For (ii), since $N_Gk[G]\ne 0$, only sufficiency requires treatment.
Suppose there is $v\in V$ with $N_Gv\ne 0$, and let $1\mapsto v$
determine $k[G]\to V$.
Then $k[G]^G\to V^G$ is injective, so as in the proof of (i),
$k[G]\to V$ is injective, and $k[G]$ splits off as a direct summand.
\end{proof}

\begin{proof}[Proof of Theorem \ref{thm.modulebound}]
We suppose that $G$ is nontrivial.
By the structure of projective $\bZ[G]$-modules and the finiteness of $\Cl(\bZ[G])$, the theorem is equivalent to the same statement, with $\sim_s$ in place of $\sim_f$; we prove the statement in this form.

We first treat the case that $G$ is a $p$-group.
We take $M$ to be a $G$-lattice, obeying the stated bound, and let $V=M/pM$, an $\bF_p[G]$-module.
We have the exact sequence of cohomology
\[ 0\to \widehat{\rH}^0(G,M)/p\widehat{\rH}^0(G,M)\to \widehat{\rH}^0(G,V)
\to \rH^1(G,M)[p]\to 0, \]
which gives
\[ |\widehat{\rH}^0(G,V)|\le p^c. \]
Notice that a decomposition $V=\bF_p[G]\oplus W$ may be lifted
to a decomposition $M=P\oplus N$, for some projective $\bZ[G]$-module $P$ of rank $1$.
So if we suppose that $M$ does not admit such a decomposition, then
$\widehat{\rH}^0(G,V)=V^G$ by Lemma \ref{lem.pgroup} (ii),
thus $\rk_{\bZ} M\le c\cdot |G|$ by
Lemma \ref{lem.pgroup} (i).
Generally, we obtain $M\cong Q\oplus N$ with $Q$ projective
and $\rk_{\bZ} N\le c\cdot |G|$.
There are finitely many possibilities for the isomorphism type of
$N$ by the Jordan-Zassenhaus theorem.

The result for general $G$ is obtained by reduction to the case of $p$-groups,
using the isomorphism
\[ \mathrm{Ind}^G_{P_p}\mathrm{Res}^G_{P_p}M\cong \bZ[G/P_p]\otimes M \]
for a $G$-module $M$, where $G$ acts diagonally on $\bZ[G/P_p]\otimes M$.
We have
\[ M\to \bZ[G/P_p]\otimes M\qquad\text{and}\qquad \bZ[G/P_p]\otimes M\to M, \]
given by 
$$
x\mapsto \sum_{gP_p\in G/P_p}gP_p\otimes x, \quad \text{ respectively, } \quad gP_p\otimes x\mapsto x;
$$
the composite is multiplication by $[G:P_p]$.
Since the indices $[G:P_p]$ for $p$ dividing $|G|$ have greatest common divisor $1$, we may obtain $M$ as a direct summand of
\[ \bigoplus_{p\mid |G|}\mathrm{Ind}^G_{P_p}\mathrm{Res}^G_{P_p}M. \]
We apply the treatment in the previous paragraph to express
\[ \mathrm{Res}^G_{P_p}M\cong Q_p\oplus N_p, \]
where $Q_p$ is a projective $\bZ[P_p]$-module and $\rk_{\bZ}N_p\le c\cdot |G|$.
Applying $\mathrm{Ind}^G_{P_p}$, which sends projective modules to projective modules and multiplies rank by $[G:P_p]$, we find that $M$ is a direct summand of a sum of a projective module and a $G$-lattice $N$ of rank 
$$
\le c\bigl(\sum_{p\mid |G|}[G:P_p]\bigr)|G|.
$$
As before, $N$ is constrained to finitely many isomorphism classes by the Jordan-Zassenhaus theorem.

We are thus reduced to showing that any $G$-lattice $N$ admits only finitely many retracts, up to isomorphism, in the category $\mathrm{stmod}(\bZ[G])$.
A retract of $N$ in $\mathrm{stmod}(\bZ[G])$ necessarily arises up to isomorphism from an idempotent element of $\underline{\End}_G(N)$.
As above, there are
\[ N\to \bZ[G]\otimes N\qquad\text{and}\qquad \bZ[G]\otimes N\to N, \]
whose composite is multiplication by $|G|$.
Since $\bZ[G]\otimes N$ is projective,
the ring $\underline{\End}_G(N)$ is annihilated by $|G|$, thus is finite.
\end{proof}

\begin{rema}
\label{rem.notwithboundG}
It is necessary to pass to $p$-Sylow groups in the statement of Theorem \ref{thm.modulebound}.
In fact, if $G$ is not a $p$-group, the
$G$-lattices with trivial $\widehat{\rH}^0(G,M)$ and $\rH^1(G,M)$ represent infinitely many equivalence classes for $\sim_f$.
Indeed, there exist $p\mid |G|$,
a $p$-Sylow subgroup $P$, and $g\in G$, $g\notin P$, such that the subgroups $gPg^{-1}$ and $P$ intersect nontrivially.
(Otherwise the $[G:P]$ sets
$gPg^{-1}\setminus \{1\}$ would be
pairwise disjoint, forcing at least half
the elements of $G$ to have order a positive power of $p$ and leading to a contradiction when the argument is repeated with another prime divisor of $|G|$.)
Let $c$ be an element of $gPg^{-1}\cap P$ of order $p$ and $C=\langle c\rangle$.
A computation with Tate cohomology reveals that
\[ M=\ker\bigl(\bZ[G]\to \bF_p[G/P]/\bF_p\bigr) \]
(quotient of $\bF_p[G/P]$ by the invariant copy of $\bF_p$ and map from $\bZ[G]$, sending $1$ to the class of $[P]$)
satisfies $\widehat{\rH}^0(G,M)=0=\rH^1(G,M)$.
But $\widehat{\rH}^0(C,M)$ and $\rH^1(C,M)$ are nontrivial, so
sums of copies of $M$ represent infinitely many equivalence classes for $\sim_f$.
\end{rema}

\bibliographystyle{plain}
\bibliography{stablyperm}

\end{document}